\documentclass[11pt,a4paper]{article}
\usepackage[T1]{fontenc}
\usepackage[utf8]{inputenc}
\usepackage{lmodern}
\usepackage[margin=25mm]{geometry}
\usepackage{amsmath,amssymb,amsthm,mathtools,cite,booktabs}
\usepackage[colorlinks=true,linkcolor=blue,citecolor=blue,urlcolor=blue]{hyperref}
\hypersetup{pdftitle={A Sharp Curvature-Ratio Threshold for Scalar Entropy along Generalized Yamabe Flows},pdfauthor={Xiang-Zhi Cao},pdfkeywords={Yamabe flow, scalar curvature, relative entropy, covariance inequality, sharp threshold}}
\allowdisplaybreaks
\newtheorem{theorem}{Theorem}[section]
\newtheorem{proposition}[theorem]{Proposition}
\newtheorem{lemma}[theorem]{Lemma}
\newtheorem{corollary}[theorem]{Corollary}
\theoremstyle{definition}

\newtheorem{example}[theorem]{Example}
\theoremstyle{remark}
\newtheorem{remark}[theorem]{Remark}
\numberwithin{equation}{section}
\newcommand{\dd}{\mathrm{d}}
\newcommand{\Ent}{\mathcal H}
\newcommand{\Cov}{\operatorname{Cov}}
\newcommand{\Var}{\operatorname{Var}}
\newcommand{\Ric}{\operatorname{Ric}}
\newcommand{\Vol}{\operatorname{Vol}}

\newcommand{\T}{\mathbb T}
\newcommand{\R}{\mathbb R}
\title{A Sharp Curvature-Ratio Threshold for Scalar Entropy along Generalized Yamabe Flows}
\author{Xiang-Zhi Cao\thanks{School of Information Engineering, Nanjing Xiaozhuang University, Nanjing 211171, China.}}
\date{}
\begin{document}
\maketitle

\begin{abstract}
We study scalar relative entropy along generalized Yamabe flows $\partial_tg=(\psi(-R)-c(t))g$ with negative scalar curvature on closed connected manifolds $M^n$, $n\ge3$, where $\psi'>0$ and $c(t)$ is spatially constant. This entropy compares normalized scalar-curvature mass with normalized volume. We prove that the largest universal bound on the scalar-curvature ratio ensuring its monotonicity is the number $r_n>1$ determined by $\frac{r_n\log r_n}{r_n-1}=\frac{n}{n-2}$, independently of $\psi$. The same sharp threshold applies to the weaker condition that the ratio of the maximum of $-R$ to its volume average is at most $r_n$. Both ratio bounds are preserved, and the entropy decreases strictly unless the scalar curvature is spatially constant. A mean-dependent covariance estimate, obtained by an elementary change of measure and the covariance inequality for oppositely ordered functions, gives the dissipation criterion. For each fixed $\psi$ and every larger ratio bound, we construct smooth metrics with negative scalar curvature on $\Sigma^2\times\mathbb T^{n-2}$, where $\Sigma^2$ is a closed hyperbolic surface. These metrics satisfy the prescribed bound and have positive initial entropy derivative along their volume-normalized flows. The threshold is therefore sharp among closed geometric flows. Using the established global existence theory, we also obtain an explicit upper bound for entry into the monotonicity range and a subsequent exponential entropy-decay estimate for the volume-normalized flow.
\end{abstract}


\section{Introduction and main results}\label{sec:introduction}

The Yamabe flow deforms a metric within its conformal class toward constant scalar curvature. The negative scalar-curvature case of the volume-normalized classical flow is covered by the existence and convergence theory of Ye \cite{Ye1994}. Lye, Vertman and Vitti \cite{LVV2025} studied the generalized volume-normalized equation
\[
\partial_tg=\left(f(R)-\frac{1}{\Vol_g(M)}\int_M f(R)\,\dd\mu_g\right)g,
\qquad f'<0.
\]
Their Theorem~1.2 gives short-time existence, and Theorem~1.3 establishes global existence and convergence for initial metrics of negative scalar curvature. We use this theory with $f(R)=\psi(-R)$ to study a scalar relative entropy along the flow.

When $u=-R>0$, normalized volume and normalized scalar-curvature mass define two natural probability measures. Their relative entropy measures the spatial variation of $u$ and vanishes precisely when the scalar curvature is constant. Convergence to constant scalar curvature does not by itself determine whether this entropy decreases at every time. In dimensions $n\ge3$, its evolution consists of a nonpositive diffusion term and two covariance terms with opposite signs. We determine the largest universal bound on $\frac{\max u}{\min u}$ that guarantees entropy dissipation and show that the same optimal constant governs the weaker condition involving $\frac{\max u}{m}$, where $m$ is the volume average. The optimality of both criteria is realized by smooth closed geometric flows.

\subsection{The flow, the entropy, and the threshold}

Let $M^n$ be a smooth, closed, connected manifold of dimension $n\ge3$. We consider the flow
\begin{equation}\label{eq:flow}
\partial_tg=(\psi(u)-c(t))g,\qquad u=-R_g>0,
\end{equation}
where $\psi\in C^\infty((0,\infty))$ satisfies $\psi'>0$ and $c(t)$ is a smooth scalar-valued function of time. For general $c(t)$, all assertions are understood on an interval on which the solution is smooth and its scalar curvature is negative. The volume-normalized choice is
\begin{equation}\label{eq:normalization}
c(t)=\int_M\psi(u)\,\dd\pi,
\qquad \dd\pi=\frac{\dd\mu_g}{V},\qquad V=\int_M\dd\mu_g.
\end{equation}
This choice preserves the initial volume, which may be arbitrary. Taking $\psi(u)=u$ gives the classical Yamabe flow: $c=0$ in the unnormalized case and $c=\int_Mu\,\dd\pi$ in the volume-normalized case.

Set
\begin{equation}\label{eq:probabilities}
A=\int_Mu\,\dd\mu_g,\qquad m=\frac{A}{V},\qquad
\dd\nu=\frac{u\,\dd\mu_g}{A}=\frac{u}{m}\,\dd\pi.
\end{equation}
The scalar relative entropy is
\begin{equation}\label{eq:entropy}
\Ent(g)=D(\nu\Vert\pi)
=\frac{1}{A}\int_Mu\log\frac{u}{m}\,\dd\mu_g.
\end{equation}
All logarithms are natural. Jensen's inequality gives $\Ent\ge0$, with equality if and only if $u$ is spatially constant. The entropy is invariant under constant rescaling of the metric: under $g\mapsto\lambda g$, both $u$ and $m$ are multiplied by $\lambda^{-1}$, leaving the probability measures in \eqref{eq:probabilities} unchanged.

For a probability measure $\sigma$, write
\[
\Cov_\sigma(F,G)=\int FG\,\dd\sigma
-\left(\int F\,\dd\sigma\right)\left(\int G\,\dd\sigma\right),
\qquad \Var_\sigma(F)=\Cov_\sigma(F,F).
\]
Define
\begin{equation}\label{eq:K}
K(r)=\frac{r\log r}{r-1}\quad(r>1),\qquad K(1)=1,
\qquad
\Gamma_n(r)=\frac n2-\frac{n-2}{2}K(r).
\end{equation}
Since $K$ is strictly increasing from $1$ to infinity, there is a unique $r_n>1$ such that
\begin{equation}\label{eq:threshold}
\boxed{\frac{r_n\log r_n}{r_n-1}=\frac{n}{n-2}.}
\end{equation}

\begin{theorem}[Sharp universal ratio threshold]\label{thm:main}
Let $n\ge3$ and let $\psi\in C^\infty((0,\infty))$ satisfy $\psi'>0$.
\begin{enumerate}
\item Let $g(t)$ be a smooth solution of \eqref{eq:flow} on $[0,T)$ with $R_g<0$, and set
\[
r(t)=\frac{\max_M u(\cdot,t)}{\min_M u(\cdot,t)},
\qquad \widehat r(t)=\frac{\max_M u(\cdot,t)}{m(t)}.
\]
Both $r$ and $\widehat r$ are nonincreasing. If $\widehat r(0)\le r_n$ (in particular, if $r(0)\le r_n$), then for all $t\in[0,T)$,
\begin{equation}\label{eq:main-dissipation}
\Ent'(t)\le-\frac{n-1}{A}
\int_M\frac{\psi'(u)|\nabla u|^2}{u}\,\dd\mu_g\le0.
\end{equation}
Equality $\Ent'(t)=0$ holds if and only if the scalar curvature is spatially constant at time $t$.
\item Fix a closed hyperbolic surface $\Sigma^2$. For every $r>r_n$, there is a smooth metric $g_0$ on $\Sigma^2\times\T^{n-2}$ such that
\begin{equation}\label{eq:sharp-example}
R_{g_0}<0,\qquad
r_n<\frac{\max_M(-R_{g_0})}{\min_M(-R_{g_0})}<r,
\qquad \Ent'(0)>0
\end{equation}
along the volume-normalized flow \eqref{eq:flow}--\eqref{eq:normalization} with initial metric $g_0$.
\end{enumerate}
Moreover, the examples in part (2) satisfy $r_n<\widehat r(0)\le r(0)<r$. Thus, for each fixed admissible $\psi$, $r_n$ is the largest universal upper bound on either $r$ or $\widehat r$ that guarantees nonincrease of $\Ent$ over closed connected $n$-manifolds and their metrics.
\end{theorem}

The endpoint $\widehat r=r_n$ is included: diffusion gives strict dissipation whenever the scalar curvature is nonconstant. The threshold follows by combining the entropy balance in Section~\ref{sec:balance} with the mean-dependent covariance estimate in Section~\ref{sec:covariance}. The maximum principle and the evolution of the average in Section~\ref{sec:pinching} preserve the ratio conditions. The warped product construction in Section~\ref{sec:sharpness} establishes optimality among criteria depending only on either ratio. Above the threshold, the sign of the entropy derivative also depends on the curvature distribution and the diffusion term.

The following table gives numerical values of the threshold.
\begin{center}
\begin{tabular}{@{}rrrrrrr@{}}
\toprule
$n$&3&4&5&6&8&10\\
\midrule
$r_n$&16.801016&4.921554&3.084104&2.396999&1.832828&1.590761\\
\bottomrule
\end{tabular}
\end{center}

For arbitrary initial metrics of negative scalar curvature, the volume-normalized flow enters the monotonicity range in finite time. The estimates in Section~\ref{sec:normalized} give an explicit upper bound for the entry time and exponential entropy decay thereafter.

\begin{theorem}[Entry time and entropy decay]\label{thm:entry}
Let $g_0$ be a smooth metric with $R_{g_0}<0$, and let $g(t)$ denote the volume-normalized generalized Yamabe flow with initial metric $g_0$. Set
\[
a_0=\min_M(-R_{g_0}),\qquad b_0=\max_M(-R_{g_0}),\qquad
r_0=\frac{b_0}{a_0},\qquad
\delta_0=\min_{s\in[a_0,b_0]}\psi'(s),\qquad \kappa=a_0\delta_0.
\]
The flow exists for every $t\ge0$ by \cite[Theorem~1.3]{LVV2025}, and
\begin{equation}\label{eq:ratio-exponential}
1\le r(t)\le\exp\!\left((\log r_0)e^{-\kappa t}\right).
\end{equation}
The same estimate holds with $r(t)$ and $r_0$ replaced by $\widehat r(t)$ and $\widehat r_0=\frac{b_0}{m(0)}$, respectively.
If $\widehat r_0>1$, fix $1<q<r_n$ and define
\begin{equation}\label{eq:Tq}
T_q=\frac{1}{\kappa}\max\left\{0,\log\frac{\log \widehat r_0}{\log q}\right\}.
\end{equation}
Then, for every $t\ge T_q$,
\begin{equation}\label{eq:entropy-exponential}
\Ent(t)\le\Ent(T_q)
\exp\!\left(-2\Gamma_n(q)\kappa(t-T_q)\right).
\end{equation}
If $r_0=1$, the normalized flow is stationary and $\Ent\equiv0$.
\end{theorem}

\subsection{Relation to existing results}

The global existence and convergence theory used above is due to Lye, Vertman and Vitti \cite{LVV2025}. Their Proposition~4.2, specifically equation~(4.2) in its proof, also gives exponential decay of scalar oscillation. Their Lemma~2.1 and Appendix~B contain the scalar and scalar-moment evolution formulas underlying the entropy balance. The moment identity in Lemma~B.2 is stated for $p\ge2$; when the scalar curvature is strictly negative, the same calculation extends to $p$ near $1$. Differentiating at $p=1$ and normalizing yields the balance used here.

Scalar-moment estimates also appear in the work of Chen and Wang \cite[Lemma~4.1]{ChenWang2023} on Yamabe flow on asymptotically flat manifolds. Other entropy functionals capture different aspects of the flow. Su\'arez-Serrato and Tapie \cite{SuarezTapie2012} study volume entropy and conformal entropy rigidity, while Ciraolo, Figalli and Maggi \cite{CFM2018} obtain a quantitative relative-entropy convergence estimate for a related fast diffusion equation. The functional \eqref{eq:entropy} concerns the distribution of scalar-curvature mass relative to the evolving volume measure.

For sharp comparisons of relative entropies and other divergences, we refer to Sason and Verd\'u \cite{SasonVerdu2016}. The covariance estimate used here follows from the classical covariance inequality for oppositely ordered functions after a second change of measure, together with Jensen's inequality. We include the proof to make the dependence on the curvature distribution explicit. Its endpoint and mean-dependent forms balance the two reaction terms in \eqref{eq:balance}, yielding monotonicity criteria that are uniform in the speed. The geometric contribution is the preservation and optimality of these criteria, with sharpness realized by closed metrics rather than just probability laws. The entry-time and decay estimates use the existing normalized-flow theory.

The author's related unpublished manuscript, \emph{Scalar Entropy and Source Terms in Harmonic Ricci Flow on Surfaces}, uses the same relative-entropy functional and covariance approach for the modified scalar curvature of the harmonic Ricci system. That work studies source terms generated by the coupling, examples of entropy growth, and decay criteria depending on those sources. Here the focus is on negative scalar curvature in dimensions $n\ge3$: the reaction terms admit a universal curvature-ratio threshold, independent of the speed function, whose sharpness is realized by smooth closed metrics.

\section{Scalar evolution and the entropy balance}\label{sec:balance}

We use the convention $\Delta=\operatorname{div}\nabla$, so that $\Delta$ is nonpositive on $L^2$, and write $R$ for the scalar curvature. In all evolution formulas, gradients, Laplacians and measures are taken with respect to $g(t)$.

\begin{lemma}[Conformal variation]\label{lem:evolution}
Along a smooth solution of \eqref{eq:flow},
\begin{equation}\label{eq:u-evolution}
\partial_tu=(n-1)\Delta\psi(u)-u(\psi(u)-c),
\qquad
\partial_t\dd\mu_g=\frac n2(\psi(u)-c)\,\dd\mu_g.
\end{equation}
Writing $\beta=\frac{n-2}{2}$, we also have
\begin{equation}\label{eq:AV-evolution}
A'=\beta\int_Mu(\psi(u)-c)\,\dd\mu_g,
\qquad V'=\frac n2\int_M(\psi(u)-c)\,\dd\mu_g.
\end{equation}
\end{lemma}

\begin{proof}
Under a metric variation $\partial_tg=h$, the scalar curvature satisfies
\[
\partial_tR=-\Delta(\operatorname{tr}_g h)
+\nabla^i\nabla^j h_{ij}-\langle h,\Ric\rangle.
\]
For $h=\rho g$, this becomes $\partial_tR=-(n-1)\Delta\rho-\rho R$, while $\partial_t\dd\mu_g=\frac n2\rho\,\dd\mu_g$. Taking $\rho=\psi(u)-c$ and using the spatial constancy of $c$ gives \eqref{eq:u-evolution}. These are the conformal evolution formulas of \cite[Lemma~2.1]{LVV2025}, expressed in our notation. Since $M$ is closed, integrating $u_t+\frac n2u(\psi(u)-c)$ gives the identity for $A'$. Integrating the volume-form evolution gives the identity for $V'$.
\end{proof}

\begin{proposition}[Entropy balance]\label{prop:balance}
For every smooth solution of \eqref{eq:flow} with $u>0$, define
\begin{equation}\label{eq:I}
I_\psi=\int_M\frac{\psi'(u)|\nabla u|^2}{u}\,\dd\mu_g.
\end{equation}
Then
\begin{equation}\label{eq:balance}
\boxed{\Ent'
=-\frac{n-1}{A}I_\psi
-\frac n2\frac{\Cov_\pi(\psi(u),u)}{m}
+\frac{n-2}{2}\Cov_\nu(\psi(u),\log u).}
\end{equation}
In particular, the normalization term $c(t)$ drops out of this identity.
\end{proposition}

\begin{proof}
Set $F=\int_Mu\log u\,\dd\mu_g$. Differentiating with \eqref{eq:u-evolution} and integrating by parts gives
\begin{align}
F'
&=(n-1)\int_M(1+\log u)\Delta\psi(u)\,\dd\mu_g\notag\\
&\quad+\int_Mu(\psi(u)-c)\left(\beta\log u-1\right)\,\dd\mu_g\notag\\
&=-(n-1)I_\psi
+\int_Mu(\psi(u)-c)\left(\beta\log u-1\right)\,\dd\mu_g.
\label{eq:F-evolution}
\end{align}
Since $\Ent=\frac FA-\log\frac AV$,
\begin{equation}\label{eq:quotient-derivative}
\Ent'=\frac{F'}{A}-\frac{F}{A}\frac{A'}{A}-\frac{A'}{A}+\frac{V'}{V}.
\end{equation}
Substitution of \eqref{eq:AV-evolution} and \eqref{eq:F-evolution}, together with $\beta+1=\frac n2$, yields
\[
\Ent'=-\frac{n-1}{A}I_\psi
+\beta\Cov_\nu(\psi(u),\log u)
-\frac n2\left(\int_M\psi(u)\,\dd\nu-\int_M\psi(u)\,\dd\pi\right).
\]
The spatially constant term $c(t)$ drops out of both the covariance and the difference of expectations. Finally,
\[
\int_M\psi(u)\,\dd\nu-\int_M\psi(u)\,\dd\pi
=\frac{\Cov_\pi(\psi(u),u)}{m},
\]
which proves \eqref{eq:balance}.
\end{proof}

Both covariances in \eqref{eq:balance} are nonnegative, since $\psi$ and the logarithm are increasing. Their coefficients have opposite signs when $n\ge3$. Comparing these terms will determine the sharp curvature-ratio threshold.

\begin{remark}[Mass normalization is essential]\label{rem:raw-entropy}
If $E=A\Ent=\int_Mu\log\frac um\,\dd\mu_g$, then
\begin{equation}\label{eq:raw-entropy}
E'=A\Ent'+\frac{n-2}{2}
\left(\int_M\psi(u)\,\dd\nu-c(t)\right)E.
\end{equation}
Theorem~\ref{thm:main} therefore gives no monotonicity conclusion for $E$. The cancellation of $c$ in \eqref{eq:balance} holds at each time. For a general nonhomogeneous $\psi$, it does not identify flows with different normalizations through a constant metric rescaling or a time reparametrization.
\end{remark}

\begin{remark}[Relation to scalar moments]
Since $u>0$, differentiation and integration by parts give, for every real $p$,
\begin{equation}\label{eq:moments}
\frac{\dd}{\dd t}\int_Mu^p\,\dd\mu_g
=-p(p-1)(n-1)\int_Mu^{p-2}\psi'(u)|\nabla u|^2\,\dd\mu_g
+\left(\frac n2-p\right)\int_Mu^p(\psi(u)-c)\,\dd\mu_g.
\end{equation}
For the volume-normalized flow, the corresponding scalar-moment formula is given in \cite[Lemma~B.2]{LVV2025} for $p\ge2$. Positivity of $u$ allows the same calculation for every real $p$ on compact time subintervals. Differentiating \eqref{eq:moments} with respect to $p$ at $p=1$ recovers \eqref{eq:F-evolution}. The direct derivation above records the contributions of the mass and volume normalizations in \eqref{eq:entropy}.
\end{remark}

\section{A mean-dependent covariance comparison}\label{sec:covariance}

We use the elementary identity
\begin{equation}\label{eq:pairwise}
\Cov_\sigma(F,G)=\frac12\iint
(F(x)-F(y))(G(x)-G(y))\,\dd\sigma(x)\,\dd\sigma(y).
\end{equation}
In particular, functions of a single real variable that are ordered in the same (respectively, opposite) direction have nonnegative (respectively, nonpositive) covariance.

\begin{theorem}[Covariance under size biasing]\label{thm:covariance}
Let $X$ be a random variable on a probability space with measure $\pi$, with $0<a\le X\le b<\infty$ almost everywhere. Set
\[
m=\int X\,\dd\pi,\qquad \dd\nu=\frac{X}{m}\,\dd\pi.
\]
For every nondecreasing function $\psi:[a,b]\to\R$,
\begin{equation}\label{eq:covariance-mean}
\Cov_\nu(\psi(X),\log X)
\le K\!\left(\frac bm\right)\frac{\Cov_\pi(\psi(X),X)}{m}.
\end{equation}
Consequently,
\begin{equation}\label{eq:covariance}
\Cov_\nu(\psi(X),\log X)
\le K\!\left(\frac ba\right)\frac{\Cov_\pi(\psi(X),X)}{m}.
\end{equation}
If $a<b$ and $\psi(b)>\psi(a)$, the coefficient in \eqref{eq:covariance} is optimal over all laws supported on $[a,b]$.
\end{theorem}

\begin{proof}
Set $Y=\frac1X$, $d=\int Y\,\dd\nu=\frac1m$, $\ell=\frac1b$, and $G=-\psi(X)$. As a function of $Y$, $G=-\psi(\frac1Y)$ is nondecreasing. Directly from the definition of $\nu$,
\begin{equation}\label{eq:cov-change}
\Cov_\nu(G,\log Y)=\Cov_\nu(\psi(X),\log X),
\qquad
\Cov_\nu(G,Y)=\frac{\Cov_\pi(\psi(X),X)}{m^2}.
\end{equation}
If $d=\ell$, then $Y=\ell$ almost everywhere, and both sides of the desired estimate vanish. Otherwise define the probability measure $\omega$ and the logarithmic divided difference $L$ by
\[
\dd\omega=\frac{Y-\ell}{d-\ell}\,\dd\nu,
\qquad L(y)=\frac{\log y-\log\ell}{y-\ell},\quad L(\ell)=\frac1\ell.
\]
The concavity of the logarithm implies that $L$ is nonincreasing on $[\ell,\infty)$. By \eqref{eq:pairwise}, $\Cov_\omega(G,L(Y))\le0$. Writing $\overline G=\int G\,\dd\nu$, we obtain
\begin{align*}
\Cov_\nu(G,\log Y)
&=(d-\ell)\int(G-\overline G)L(Y)\,\dd\omega\\
&\le(d-\ell)\left(\int(G-\overline G)\,\dd\omega\right)
\left(\int L(Y)\,\dd\omega\right)\\
&=\Cov_\nu(G,Y)\frac{\int\log Y\,\dd\nu-\log\ell}{d-\ell}.
\end{align*}
Since $\Cov_\nu(G,Y)\ge0$, Jensen's inequality gives
\[
\Cov_\nu(G,\log Y)
\le\Cov_\nu(G,Y)\frac{\log d-\log\ell}{d-\ell}
=m K\!\left(\frac bm\right)\Cov_\nu(G,Y).
\]
Combining this inequality with \eqref{eq:cov-change} proves \eqref{eq:covariance-mean}. Moreover,
\[
K'(r)=\frac{r-1-\log r}{(r-1)^2}>0\qquad(r>1).
\]
Since $m\ge a$ and the covariance on the right-hand side is nonnegative, \eqref{eq:covariance} follows.

\smallskip\noindent\emph{Optimality of the endpoint coefficient.}
Suppose that $a<b$ and $\psi(b)>\psi(a)$. On $[a,b]$, let $X$ be the identity random variable and, for $0<p<1$, set
\begin{equation}\label{eq:binary}
\pi_p=(1-p)\delta_a+p\delta_b,\qquad
m_p=(1-p)a+pb,\qquad \dd\nu_p=\frac{X}{m_p}\,\dd\pi_p.
\end{equation}
Direct computation gives
\begin{align*}
\Cov_{\pi_p}(\psi(X),X)
&=p(1-p)(\psi(b)-\psi(a))(b-a),\\
\Cov_{\nu_p}(\psi(X),\log X)
&=\frac{p(1-p)ab}{m_p^2}(\psi(b)-\psi(a))\log\frac ba.
\end{align*}
Writing $r=\frac ba$, we obtain
\begin{equation}\label{eq:binary-ratio}
\frac{\Cov_{\nu_p}(\psi(X),\log X)}
{\frac{\Cov_{\pi_p}(\psi(X),X)}{m_p}}
=\frac{ab\log\frac ba}{m_p(b-a)}
=\frac{K(r)}{1+p(r-1)}\longrightarrow K(r)
\end{equation}
as $p\downarrow0$. This proves optimality.
\end{proof}

\begin{remark}
The bound in \eqref{eq:covariance-mean} is strictly stronger than the endpoint bound for every nonconstant $X$ with $a=\operatorname{ess\,inf}X$ and $b=\operatorname{ess\,sup}X$ whenever the covariance on the right is positive. For a fixed $a<m<b$ and a strictly increasing $\psi$, the mean-dependent coefficient is itself optimal among laws on $[a,b]$ with mean $m$: take two-point laws supported at $a_j$ and $b$, with $a<a_j<m$ and $a_j\uparrow m$, assigning mass $p_j=\frac{m-a_j}{b-a_j}$ to $b$. Formula \eqref{eq:binary-ratio}, with $a$ replaced by $a_j$, gives the quotient $\frac{a_j}{m}K(\frac b{a_j})$, which tends to $K(\frac bm)$. Neither optimality statement asserts attainment by a nonconstant smooth density.
\end{remark}

\section{Ratio preservation and entropy monotonicity}\label{sec:pinching}

\begin{proposition}[Quantitative dissipation]\label{prop:dissipation}
Along any smooth solution of \eqref{eq:flow} with $u>0$, set $r=\frac{\max_Mu}{\min_Mu}$ and $\widehat r=\frac{\max_Mu}{m}$. Then
\begin{equation}\label{eq:quantitative-dissipation}
\begin{aligned}
\Ent'&\le-\frac{n-1}{A}I_\psi
-\Gamma_n(\widehat r)\frac{\Cov_\pi(\psi(u),u)}{m}\\
&\le-\frac{n-1}{A}I_\psi
-\Gamma_n(r)\frac{\Cov_\pi(\psi(u),u)}{m}.
\end{aligned}
\end{equation}
In particular, $\widehat r\le r_n$ implies \eqref{eq:main-dissipation}, whose upper bound is strictly negative unless $u$ is constant.
\end{proposition}

\begin{proof}
Apply Theorem~\ref{thm:covariance} to $u$ with respect to normalized volume. Substituting \eqref{eq:covariance-mean} into \eqref{eq:balance} gives the first inequality in \eqref{eq:quantitative-dissipation}. The pairwise identity \eqref{eq:pairwise} gives $\Cov_\pi(\psi(u),u)\ge0$. Since $\widehat r\le r$ and $K$ is increasing, the second inequality follows. Also $\Gamma_n(\widehat r)\ge0$ if and only if $\widehat r\le r_n$. Since $M$ is connected, $u>0$ and $\psi'>0$, the condition $I_\psi=0$ is equivalent to spatial constancy of $u$. In that case, the diffusion term and both covariances vanish in \eqref{eq:balance}.
\end{proof}

\begin{lemma}[Preservation of the ratio]\label{lem:ratio}
Let $g(t)$ be as in Proposition~\ref{prop:dissipation}, and set
\[
a(t)=\min_Mu(\cdot,t),\qquad b(t)=\max_Mu(\cdot,t).
\]
These functions are Lipschitz on every compact subinterval of smooth existence and satisfy, for almost every $t$,
\begin{equation}\label{eq:extrema}
a'\ge-a(\psi(a)-c),\qquad
b'\le-b(\psi(b)-c).
\end{equation}
Consequently
\begin{equation}\label{eq:ratio-differential}
\frac{\dd}{\dd t}\log\frac{b}{a}
\le-\psi(b)+\psi(a)\le0
\end{equation}
for almost every $t$. Both $r(t)=\frac{b(t)}{a(t)}$ and $\widehat r(t)=\frac{b(t)}{m(t)}$ are nonincreasing. More precisely,
\begin{equation}\label{eq:mean-ratio-differential}
\frac{\dd}{\dd t}\log\frac{b}{m}
\le-\psi(b)+\int_M\psi(u)\,\dd\pi
-\frac{n-2}{2}\frac{\Cov_\pi(\psi(u),u)}{m}\le0
\end{equation}
for almost every $t$.
\end{lemma}

\begin{proof}
Smoothness and compactness give a uniform bound on $u_t$ on each compact time interval, so the spatial extrema are Lipschitz functions of time. At a spatial maximum of $u$, we have $\nabla u=0$, $\Delta u\le0$, and
\[
\Delta\psi(u)=\psi'(u)\Delta u+\psi''(u)|\nabla u|^2\le0.
\]
At a spatial minimum, the opposite inequality holds. The standard differentiation rule for spatial extrema, applied to \eqref{eq:u-evolution}, gives \eqref{eq:extrema} for almost every $t$. Dividing by the positive extrema and subtracting eliminates $c$ and gives \eqref{eq:ratio-differential}. Integration shows that $r(t)$ is nonincreasing. To control $\widehat r$, use \eqref{eq:AV-evolution} and $m=\frac AV$ to obtain
\begin{align*}
\frac{m'}m
&=\frac{n-2}{2}\left(\int_M\psi(u)\,\dd\nu-c\right)
-\frac n2\left(\int_M\psi(u)\,\dd\pi-c\right)\\
&=c-\int_M\psi(u)\,\dd\pi
+\frac{n-2}{2}\frac{\Cov_\pi(\psi(u),u)}{m}.
\end{align*}
Subtracting from the upper bound for $\frac{b'}b$ in \eqref{eq:extrema} gives \eqref{eq:mean-ratio-differential}. The final inequality follows from the monotonicity of $\psi$ and the nonnegativity of the covariance. Integration proves the assertion for $\widehat r$ as well.
\end{proof}

\begin{proof}[Proof of Theorem~\ref{thm:main}, part (1)]
By Lemma~\ref{lem:ratio}, both ratio conditions are preserved. Since $\widehat r(t)\le\widehat r(0)\le r_n$, the entropy inequality and its equality case follow from Proposition~\ref{prop:dissipation}.
\end{proof}

\begin{remark}[Meaning of equality]
Equality is characterized by constant scalar curvature; neither the Einstein condition nor constant sectional curvature is required. A metric with constant scalar curvature is stationary under the volume-normalized flow. By uniqueness \cite[Theorem~1.2]{LVV2025}, the flow remains stationary after reaching such a metric, and $\Ent$ vanishes.
\end{remark}

\begin{remark}[The two-dimensional case]
The entropy calculation also applies in dimension two, although the geometric optimality theorem is stated for $n\ge3$. The last covariance term in \eqref{eq:balance} then vanishes, giving
\[
\Ent'=-\frac{I_\psi}{A}
-\frac{\Cov_\pi(\psi(u),u)}{m}\le0
\]
without any curvature-ratio assumption. In higher dimensions, the positive coefficient $\frac{n-2}{2}$ of the covariance under scalar-curvature weighting gives rise to the finite threshold.
\end{remark}

\section{Geometric optimality of the threshold}\label{sec:sharpness}

Suitable two-point laws from Theorem~\ref{thm:covariance} make the reaction term in the entropy derivative positive above $r_n$. To prove geometric optimality, we must account for the relation between scalar curvature and its gradient. We construct smooth closed metrics whose scalar-curvature distributions approximate these laws and whose normalized diffusion term is arbitrarily small.

\subsection{A positive reaction term}

For a probability measure $\rho$ supported in a compact subinterval of $(0,\infty)$, set
\[
m_\rho=\int x\,\dd\rho(x),\qquad
\dd\widehat\rho(x)=\frac{x}{m_\rho}\,\dd\rho(x),
\]
and define
\begin{equation}\label{eq:reaction-law}
\mathcal R_\psi(\rho)
=-\frac n2\frac{\Cov_\rho(\psi(x),x)}{m_\rho}
+\frac{n-2}{2}\Cov_{\widehat\rho}(\psi(x),\log x).
\end{equation}
This quantity is continuous under weak convergence on a common compact subinterval of $(0,\infty)$: it depends continuously on the moments of $x$, $\psi(x)$, $x\psi(x)$, $x\log x$, and $x\psi(x)\log x$, while the mean remains bounded away from zero.

Fix $r>r_n$ and choose
\begin{equation}\label{eq:sab}
r_n<s<r,\qquad a>0,\qquad b=sa.
\end{equation}
For the law $\rho_p=(1-p)\delta_a+p\delta_b$, \eqref{eq:binary-ratio} gives
\begin{equation}\label{eq:positive-reaction}
\mathcal R_\psi(\rho_p)
=\frac{\Cov_{\rho_p}(\psi(x),x)}{m_p}
\left[\frac{n-2}{2}\frac{K(s)}{1+p(s-1)}-\frac n2\right].
\end{equation}
Since $\psi(b)>\psi(a)$, the first factor is positive for $0<p<1$. The inequality $K(s)>\frac{n}{n-2}$ makes the bracket positive for all sufficiently small $p>0$. Fix such a $p$ and set
\begin{equation}\label{eq:positive-margin}
\mathcal R_0=\mathcal R_\psi(\rho_p)>0.
\end{equation}

\subsection{A warped product realization}

Fix a closed hyperbolic surface $\Sigma^2$ of Gaussian curvature $-1$. For $n\ge3$, set
\begin{equation}\label{eq:fiber}
N^{n-1}=\Sigma^2\times\T^{n-3},\qquad
h=h_\Sigma+h_{\mathrm{flat}},\qquad R_h=-2,
\end{equation}
with the torus factor omitted when $n=3$. Set $k=n-1$ and identify $S^1$ with $\R/\mathbb Z$. Given a positive smooth periodic function $f$, define
\begin{equation}\label{eq:warped-metric}
g_L=L^2\,\dd s^2+f(s)^2h\qquad\text{on }S^1\times N,
\qquad L>0.
\end{equation}
The scalar curvature and volume form of $g_L$ are
\begin{align}
R_{g_L}
&=-\frac{2}{f^2}
-\frac{1}{L^2}\left(2k\frac{f''}{f}
+k(k-1)\frac{(f')^2}{f^2}\right),
\label{eq:warped-curvature}\\
\dd\mu_{g_L}&=L f^k\,\dd s\,\dd\mu_h.
\label{eq:warped-volume}
\end{align}
To verify the curvature formula, use the local coordinate $\tau=Ls$ and write $\dot f=\frac{\dd f}{\dd\tau}$. The base component of the Ricci tensor is $-k\frac{\ddot f}{f}$, and its trace in the fiber directions is
\[
\frac{R_h}{f^2}-k\frac{\ddot f}{f}
-k(k-1)\frac{\dot f^{\,2}}{f^2}.
\]
Taking the total trace and substituting $\dot f=L^{-1}f'$ and $\ddot f=L^{-2}f''$ gives \eqref{eq:warped-curvature}. Only constant negative scalar curvature of the fiber is required.

Choose the two plateau values
\begin{equation}\label{eq:plateau-values}
f_a=\sqrt{\frac2a},\qquad f_b=\sqrt{\frac2b}.
\end{equation}
Take positive lengths $\ell_a,\ell_b$ satisfying
\begin{equation}\label{eq:plateau-lengths}
\ell_a+\ell_b=1,\qquad
\frac{\ell_b}{\ell_a}
=\frac{p}{1-p}\left(\frac{f_a}{f_b}\right)^k
=\frac{p}{1-p}s^{\frac k2}.
\end{equation}
Let $f_*$ be the periodic step function equal to $f_a$ on an interval of length $\ell_a$ and to $f_b$ on the complementary interval of length $\ell_b$. With respect to the probability measure proportional to $f_*^k\,\dd s$, condition \eqref{eq:plateau-lengths} assigns probability $p$ to the value $\frac{2}{f_*^2}=b$. Thus the plateau lengths account for the volume weight $f_*^k$; the coordinate length $\ell_b$ need not equal $p$.

Convolve $f_*$ with a nonnegative periodic mollifier of mass one supported in an interval of radius $\varepsilon$. For sufficiently small $\varepsilon>0$, the resulting smooth positive function $f_\varepsilon$ satisfies
\[
f_b\le f_\varepsilon\le f_a,
\]
and retains both constant plateaus outside the two transition intervals. These plateaus have positive length, and $f_\varepsilon\to f_*$ almost everywhere as $\varepsilon\to0$. Define
\begin{equation}\label{eq:limiting-law}
U_\varepsilon=\frac{2}{f_\varepsilon^2},\qquad
\dd\pi_\varepsilon=
\frac{f_\varepsilon^k\,\dd s\,\dd\mu_h}
{\Vol_h(N)\int_{S^1}f_\varepsilon^k\,\dd s},\qquad
\rho_\varepsilon=(U_\varepsilon)_\#\pi_\varepsilon.
\end{equation}
Here $(U_\varepsilon)_\#\pi_\varepsilon$ denotes the distribution of $U_\varepsilon$ under $\pi_\varepsilon$. For every continuous $G$ on $[a,b]$,
\begin{equation}\label{eq:law-convergence}
\int G\,\dd\rho_\varepsilon
=\frac{\int_{S^1}G\!\left(\frac{2}{f_\varepsilon^2}\right)f_\varepsilon^k\,\dd s}
{\int_{S^1}f_\varepsilon^k\,\dd s}
\longrightarrow (1-p)G(a)+pG(b)
\end{equation}
by dominated convergence and \eqref{eq:plateau-lengths}. Hence
\[
\mathcal R_\psi(\rho_\varepsilon)\longrightarrow\mathcal R_0>0.
\]
Choose and fix $\varepsilon$ so small that
\begin{equation}\label{eq:fixed-transition}
\mathcal R_\psi(\rho_\varepsilon)>\frac34\mathcal R_0.
\end{equation}
We now fix $f=f_\varepsilon$, including its transition intervals and all derivatives. Only after this choice do we let $L\to\infty$.

\subsection{Suppression of diffusion and proof of sharpness}

For the metrics \eqref{eq:warped-metric}, write
\begin{equation}\label{eq:uL}
u_L=-R_{g_L}=U+L^{-2}P_f,\qquad
U=\frac2{f^2},\qquad
P_f=2k\frac{f''}{f}+k(k-1)\frac{(f')^2}{f^2}.
\end{equation}
For this fixed positive $f$, we have $u_L\to U$ in $C^\infty(S^1)$ as $L\to\infty$. Hence $u_L>0$ for all sufficiently large $L$. The normalized volume measure is
\begin{equation}\label{eq:piL}
\dd\pi_L=\frac{\dd\mu_{g_L}}{V_L}
=\frac{f^k\,\dd s\,\dd\mu_h}
{\Vol_h(N)\int_{S^1}f^k\,\dd s}
=\dd\pi_\varepsilon,
\end{equation}
so it does not depend on $L$. Therefore, with $\rho_L=(u_L)_\#\pi_L$,
\begin{equation}\label{eq:reaction-limit}
\mathcal R_\psi(\rho_L)
\longrightarrow\mathcal R_\psi(\rho_\varepsilon)>\frac34\mathcal R_0.
\end{equation}
For large $L$, these laws are supported in a common compact subinterval of $(0,\infty)$, so the preceding continuity argument applies.

Since $u_L$ depends only on $s$,
\[
|\nabla^{g_L}u_L|^2=L^{-2}(u_L')^2.
\]
Together with \eqref{eq:warped-volume}, this gives
\begin{equation}\label{eq:diffusion-small}
\frac{I_\psi(g_L,u_L)}{A_L}
=\frac1{L^2}
\frac{\displaystyle\int_{S^1}
\frac{\psi'(u_L)}{u_L}(u_L')^2f^k\,\dd s}
{\displaystyle\int_{S^1}u_Lf^k\,\dd s}
=O(L^{-2}).
\end{equation}
For fixed $f$, the second factor is uniformly bounded: $u_L$ stays in a compact positive interval and is bounded in $C^1$, while $\psi'$ is bounded on that interval. The implicit constant may depend on the fixed transition width $\varepsilon$; uniformity in $\varepsilon$ is unnecessary.

To control the curvature ratio, choose
\[
0<\eta<\min\left\{\frac a2,\frac{a(r-s)}{r+1}\right\}.
\]
For large $L$, \eqref{eq:uL} gives
\[
a-\eta\le u_L\le b+\eta,
\qquad
\frac{\max u_L}{\min u_L}
\le\frac{b+\eta}{a-\eta}<r.
\]
On the two plateaus, $f'=f''=0$, so $u_L$ takes the exact values $a$ and $b$. Consequently
\begin{equation}\label{eq:actual-ratio}
r_n<s\le\frac{\max u_L}{\min u_L}<r.
\end{equation}

Choose $L$ large enough that \eqref{eq:actual-ratio} holds, the reaction term in \eqref{eq:reaction-limit} exceeds $\frac{\mathcal R_0}{2}$, and $\frac{n-1}{A_L}I_\psi<\frac{\mathcal R_0}{4}$. Then $g_0=g_L$ has negative scalar curvature. To obtain the corresponding flow, choose a smooth function $\widetilde f:\R\to\R$ with $\widetilde f'<0$ that agrees with $\psi(-R)$ on a neighborhood of the initial scalar-curvature range. Such a function is obtained by extending the strictly negative derivative and integrating, with the value fixed at one point. Theorems~1.2 and~1.3 of \cite{LVV2025} give the smooth normalized flow with speed $\widetilde f$. Lemma~\ref{lem:normalized-range}, applied to the increasing function $u\mapsto\widetilde f(-u)$, keeps the scalar curvature in its initial range. Hence $\widetilde f(R)=\psi(-R)$ throughout the flow, which therefore solves the original equation.

The entropy balance yields
\begin{equation}\label{eq:positive-derivative}
\Ent'(0)
=-\frac{n-1}{A_L}I_\psi(g_L,u_L)+\mathcal R_\psi(\rho_L)
>\frac14\mathcal R_0>0.
\end{equation}
Since $S^1\times N$ is diffeomorphic to $\Sigma^2\times\T^{n-2}$, part~(2) of Theorem~\ref{thm:main} follows. Smoothness also gives $\Ent'(t)>0$ for all sufficiently small $t\ge0$.

\begin{remark}[Scope of geometric optimality]\label{rem:sharpness-scope}
The topology and speed function are fixed, while the metric may depend on $r$ and $\psi$. No uniform diameter bound, positive spectral-gap lower bound, or prescribed initial volume is imposed. Volume normalization preserves the volume of each initial metric; the examples need not have a common volume. For a nonhomogeneous speed, rescaling the initial metric need not preserve the sign of the entropy derivative, although $\Ent$ itself is scale invariant. Additional geometric or diffusion hypotheses may permit monotonicity beyond $r_n$.
\end{remark}

\begin{remark}[Optimality of the mean-dependent ratio condition]
For each of the metrics constructed in the proof of Theorem~\ref{thm:main}, part (2), the strict inequality $\Ent'(0)>0$ and Proposition~\ref{prop:dissipation} imply $\widehat r(0)>r_n$. Since $m(0)\ge\min u(0)$, we also have $\widehat r(0)\le r(0)<r$. Thus the same family establishes the claimed optimality for the maximum-to-mean ratio. This weaker condition is not merely an instantaneous test: its preservation was established in Lemma~\ref{lem:ratio} for arbitrary spatially constant normalizations.
\end{remark}

\section{Normalized dynamics and quantitative consequences}\label{sec:normalized}

Throughout this section, $c$ is given by \eqref{eq:normalization}. Global existence and convergence for negative initial scalar curvature follow from \cite[Theorem~1.3]{LVV2025}. We record the maximum-principle estimates used to obtain the entry time and entropy decay.

\begin{lemma}[Preserved scalar range]\label{lem:normalized-range}
Let $a_0,b_0$ be as in Theorem~\ref{thm:entry}. Along the volume-normalized flow,
\begin{equation}\label{eq:range-preserved}
0<a_0\le a(t)\le b(t)\le b_0.
\end{equation}
More precisely, $a(t)$ is nondecreasing and $b(t)$ is nonincreasing.
\end{lemma}

\begin{proof}
Since $\psi$ is increasing and $\pi$ is a probability measure,
\[
\psi(a)\le c=\int_M\psi(u)\,\dd\pi\le\psi(b).
\]
Substitution into \eqref{eq:extrema} gives $a'\ge0$ and $b'\le0$ almost everywhere. Integrating proves \eqref{eq:range-preserved} as long as $u>0$. The positive lower bound $a_0$ rules out a first zero of $u$ during smooth existence, so the bounds hold throughout that interval.
\end{proof}

\begin{proof}[Proof of Theorem~\ref{thm:entry}]
Apply \cite[Theorem~1.3]{LVV2025} to a smooth globally decreasing extension of $f(R)=\psi(-R)$ from a neighborhood of $[-b_0,-a_0]$, as in Section~\ref{sec:sharpness}. Lemma~\ref{lem:normalized-range} confines the scalar curvature to this interval, so the resulting global flow solves the equation with the original speed.

The preserved range gives the uniform positive lower bound $\delta_0=\min_{[a_0,b_0]}\psi'$. Hence
\[
\psi(b)-\psi(a)\ge\delta_0(b-a)
=\delta_0a(r-1)\ge\delta_0a_0\log r=\kappa\log r.
\]
Combining this estimate with \eqref{eq:ratio-differential} and integrating gives
\[
\log r(t)\le e^{-\kappa t}\log r_0,
\]
which is \eqref{eq:ratio-exponential}. Similarly,
\[
\psi(b)-\int_M\psi(u)\,\dd\pi
\ge\delta_0(b-m)=\delta_0m(\widehat r-1)
\ge\kappa\log\widehat r.
\]
By \eqref{eq:mean-ratio-differential}, integration gives
$\log\widehat r(t)\le e^{-\kappa t}\log\widehat r_0$.
If $\widehat r_0>1$, the definition \eqref{eq:Tq} therefore yields $\widehat r(t)\le q$ for $t\ge T_q$.

For the entropy estimate, we compare covariance and entropy through the variance of $u$. The pairwise formula and $\psi'\ge\delta_0$ on the preserved range give
\begin{equation}\label{eq:covariance-lower}
\Cov_\pi(\psi(u),u)\ge\delta_0\Var_\pi(u).
\end{equation}
Let $\Phi(x)=x\log x$. For $x,m\in[a_0,b_0]$, Taylor's theorem and $\Phi''(x)=\frac1x\le\frac1{a_0}$ give
\[
\Phi(x)\le\Phi(m)+\Phi'(m)(x-m)+\frac{(x-m)^2}{2a_0}.
\]
Integrating against $\pi$ and using $\int u\,\dd\pi=m$ yields
\begin{equation}\label{eq:entropy-variance}
\Ent=\frac{\int\Phi(u)\,\dd\pi-\Phi(m)}{m}
\le\frac{\Var_\pi(u)}{2a_0m}.
\end{equation}
For $t\ge T_q$, the monotonicity of $K$ gives $\Gamma_n(\widehat r(t))\ge\Gamma_n(q)>0$. Thus \eqref{eq:quantitative-dissipation}, \eqref{eq:covariance-lower}, and \eqref{eq:entropy-variance} imply
\begin{equation}\label{eq:entropy-gronwall}
\Ent'\le-\Gamma_n(q)\delta_0\frac{\Var_\pi(u)}{m}
\le-2\Gamma_n(q)\kappa\Ent.
\end{equation}
Gronwall's inequality gives \eqref{eq:entropy-exponential}. If $r_0=1$, the initial scalar curvature is constant, and the normalized metric equation has the stationary solution. Uniqueness then gives $\Ent\equiv0$.
\end{proof}

\begin{corollary}[Eventual monotonicity without initial pinching]\label{cor:eventual}
Under the hypotheses of Theorem~\ref{thm:entry}, the scalar relative entropy is eventually nonincreasing. For $\widehat r_0>1$, monotonicity holds for all times greater than or equal to
\begin{equation}\label{eq:Tn}
T_n=\frac1\kappa\max\left\{0,\log\frac{\log \widehat r_0}{\log r_n}\right\}.
\end{equation}
For $t\ge T_n$, $\Ent'(t)<0$ whenever the scalar curvature is nonconstant. If $r_0=1$, take $T_n=0$.
\end{corollary}

\begin{proof}
The corresponding estimate for $\widehat r$ in Theorem~\ref{thm:entry} gives $\widehat r(t)\le r_n$ for $t\ge T_n$. Apply Proposition~\ref{prop:dissipation} and its equality characterization.
\end{proof}

\begin{example}[Classical and nonlinear speeds]
For $\psi(u)=u$, we have $\delta_0=1$ and $\kappa=a_0$. Theorems~\ref{thm:main} and~\ref{thm:entry} therefore give the sharp ratio criterion and the normalized decay estimates for the classical Yamabe flow. The same threshold applies to $\psi(u)=u^p$ for every fixed $p>0$ and to $\psi(u)=\log u$, with, respectively,
\[
\kappa=a_0\min_{s\in[a_0,b_0]}p s^{p-1},
\qquad\text{and}\qquad
\kappa=\frac{a_0}{b_0}.
\]
All evaluations of $\psi$ take place in the compact positive interval \eqref{eq:range-preserved}, so no extension of $\psi$ to zero is needed.
\end{example}

\section*{Declaration on the use of generative AI}

ChatGPT was used to assist with mathematical exploration, algebraic checks, literature searches, and manuscript preparation. The author is responsible for the mathematical content and the accuracy of the statements and references.

\end{document}